\pdfoutput=1
\documentclass{imsart}
\usepackage{amsmath,amssymb,amsthm,mathtools}
\usepackage{enumitem}
\usepackage{graphicx}
\usepackage{booktabs}
\usepackage[utf8]{inputenc}
\usepackage[T1]{fontenc}

\startlocaldefs
\newcommand{\EE}{\mathbb{E}}
\newcommand{\PP}{\mathbb{P}}

\newcommand{\dR}{d_{\mathrm R}^2}
\newcommand{\pen}{\mathrm{pen}}
\newcommand{\Hell}{H^2}
\newcommand{\Q}{\mathcal Q}
\theoremstyle{plain}
\newtheorem{theorem}{Theorem}[section]
\newtheorem{proposition}[theorem]{Proposition}
\newtheorem{lemma}[theorem]{Lemma}
\newtheorem{corollary}[theorem]{Corollary}
\theoremstyle{definition}
\newtheorem{definition}[theorem]{Definition}
\newtheorem{assumption}[theorem]{Assumption}
\newtheorem{example}[theorem]{Example}
\theoremstyle{remark}
\newtheorem{remark}[theorem]{Remark}
\endlocaldefs

\begin{document}
\begin{frontmatter}
\title{Minimum description length estimation for stochastic processes:
resolvability on path space}
\runtitle{MDL for stochastic processes}
\begin{aug}
\author[A,B]{\fnms{Jocelyn}~\snm{Nemb\'e}\ead[label=e1]{jnembe@roots-insights.org}}
\address[A]{Laboratoire d'Ing\'enierie Appliqu\'ee \`a la Gestion des Entreprises, Institut National des Sciences de Gestion, Libreville, Gabon.}  
\address[B]{ROOTS-INSIGHTS, Modeling and Calculus Laboratory, Libreville, Gabon.  
\printead{e1}}
\end{aug}
\begin{abstract}
We develop a unified minimum description length (MDL) framework for
			statistical estimation from a \emph{single trajectory} of a stochastic
			process.
			Our starting point is a general oracle inequality whose risk is measured
			by the Rényi divergence of order one half, defined directly through the
			Hellinger affinity.
			Unlike classical information-domination approaches, the result requires
			only one assumption: the model penalty satisfies the Kraft inequality at
			level one half.
			
			The proof relies on a Kraft-weighted uniform Chernoff argument on path
			space and avoids the resubstitution fallacy that arises naturally for
			data-dependent likelihood estimators.
			The resulting theorem provides a common resolvability principle for a
			broad range of stochastic-process models.
			
			We derive explicit oracle inequalities for inhomogeneous Poisson
			processes, Cox processes, finite-state Markov chains and diffusion
			models.
			For each class, the associated Rényi geometry admits an explicit
			representation: an exact affinity identity for Poisson processes, its
			conditional counterpart for Cox processes, a Perron--Frobenius
			characterization for Markov chains, and a midpoint change-of-measure
			representation for diffusions.
			
			The framework further extends beyond countable model classes through
			hierarchical metric-entropy constructions, yielding adaptive estimators
			that attain minimax rates over Hölder classes without requiring prior
			knowledge of the underlying smoothness.
			Each closed-form identity is verified numerically.  The algorithmic
			counterpart of the framework --- exact computation over the quantised
			classes, compression redundancy, consistent family selection and a
			full benchmark campaign --- is developed in a companion paper.
\end{abstract}
\begin{keyword}[class=MSC2020]
\kwd[Primary ]{62G05}
\kwd{62M09}
\kwd[; secondary ]{62B10}
\kwd{94A17}
\end{keyword}
\begin{keyword}
\kwd{Minimum description length}
\kwd{oracle inequalities}
\kwd{Hellinger and R\'enyi divergences}
\kwd{point processes}
\kwd{Markov chains}
\kwd{diffusions}
\end{keyword}
\end{frontmatter}

\section{Introduction}
\label{sec:introduction}

The minimum description length (MDL) principle provides one of the
foundational approaches to statistical model selection.
Its central idea is to balance goodness of fit with model complexity by
assigning each candidate model a codelength satisfying Kraft's
inequality.
For independent observations, this viewpoint has led to a mature
statistical theory.
Beginning with the resolvability index of Barron and Cover
\cite{BarronCover1991}, oracle inequalities relate the risk of
penalized likelihood estimators to the best trade-off between
approximation error, measured by the Kullback--Leibler divergence, and
coding complexity.
Subsequent developments by Li \cite{Li1999},
Barron, Huang, Li and Luo \cite{BHLL2008},
Zhang \cite{Zhang2006},
and the modern survey of Grünwald and Roos
\cite{GrunwaldRoos2020}
have considerably broadened the scope of the MDL methodology;
computational budgets in model selection are analysed in
\cite{AgarwalBD2012}, and MDL selection for maximum-entropy families
in \cite{PandeyDukkipati2013}.

Many statistical models, however, fall outside this classical
independent-sample framework.
In applications involving stochastic processes, the observation
typically consists of a single trajectory rather than a collection of
independent samples.
Examples include counting processes observed over a finite time window,
finite-state Markov chains, diffusion paths, and Cox processes.
The corresponding likelihood ratios are defined on path spaces and are
governed by martingale or spectral structures rather than tensor-product
factorizations.
Consequently, the classical resolvability theory cannot be transferred
directly.
	
	The objective of the present paper is to develop a unified
	resolvability theory for stochastic processes observed through a single
	trajectory.
	
	Our starting point is a general oracle inequality for two-stage MDL
	estimators on an abstract measurable space.
	The risk is measured by the Rényi divergence of order one half, defined
	directly from the Hellinger affinity.
	The resulting theorem requires only one structural assumption: the
	penalty satisfies Kraft's inequality at level one half.
	
	The proof is based on a Kraft-weighted uniform Chernoff argument.
	Unlike several previous approaches, it avoids any
	information-domination hypothesis.
	More importantly, it bypasses the resubstitution argument that naturally
	arises when the selected model depends on the observed data.
	The distinction between fitting error and prediction error therefore
	becomes explicit and constitutes the conceptual core of the proof.
	
	 The master theorem serves as a common foundation for several classes of
	 stochastic processes.
	 
	 For inhomogeneous Poisson processes we derive an exact expression of the
	 Rényi divergence through the Hellinger geometry of the intensity.
	 
	 For Cox processes we obtain its conditional counterpart.
	 
	 For finite-state Markov chains we establish a spectral representation
	 based on the Perron eigenvalue of the affinity matrix together with an
	 explicit characterization of the role of ergodicity.
	 
	 For diffusion processes we derive a midpoint change-of-measure
	 representation showing that the oracle inequality itself does not rely
	 on Novikov's condition.
	 
	 Finally, the framework extends beyond countable model classes through
	 hierarchical metric-entropy constructions, yielding adaptive estimators
	 that attain minimax rates over Hölder classes while preserving the MDL
	 interpretation of the penalty.
	
	\begin{center}\footnotesize\setlength{\tabcolsep}{4pt}
		\begin{tabular}{@{}lll@{}}
			\toprule
			Class & Existing selection theory & Contribution of this paper \\
			\midrule
			Densities (i.i.d.) & \cite{BarronCover1991,Li1999,Zhang2006} & calibration; quantised counting repaired \\
			Poisson intensity & \cite{Birge2007,Baraud2011,Sart2015} & exact $\dR$ identity; MDL penalties as codes \\
			Cox / multiplicative & \cite{Aalen1978} & conditional identity, exposure condition \\
			Markov chains & --- & Perron identity; Doeblin delimitation \\
			Diffusion drift & \cite{Kutoyants2004,Dalalyan2005} & midpoint form; Novikov-free oracle \\
			\bottomrule
		\end{tabular}
	\end{center}
	
Two technical points deserve particular emphasis.

First, the oracle inequality is formulated in terms of
Kullback--Leibler approximation.
The Hellinger formulation is recovered only under explicit comparison
conditions, which are verified separately for each statistical model.

Second, the bounded-variation example illustrates that adaptive coded
partitions are genuinely necessary.
Fixed regular partitions cannot achieve the classical minimax rate,
whereas hierarchical coding restores the optimal behaviour.
	
Throughout the paper, every analytical identity is complemented by an
independent numerical verification (Section~\ref{sec:validation}).
The algorithmic development of the framework --- exact minimisation
over the quantised classes, coding and compression guarantees,
consistent family selection, and a complete benchmark campaign --- is
presented in the companion paper \cite{CompanionB}; the present paper
is self-contained on the theoretical side.
	
	\section{Setting and conventions}
	\label{sec:setting}
	
	Throughout, \((\Omega,\mathcal F)\) is a measurable space and
	\(\mu\) a \(\sigma\)-finite dominating measure on it; all probability
	laws considered are absolutely continuous with respect to \(\mu\), with
	densities denoted \(dP/d\mu\). In the applications \(\Omega\) is a path
	space: the space of locally finite counting measures on \([0,T]\) with
	its canonical \(\sigma\)-field (Sections~\ref{sec:poisson}
	and~\ref{sec:cox}; see \cite[Ch.~2, 13]{LastPenrose2017}), the product
	space \(\{1,\dots,k\}^{n+1}\) (Section~\ref{sec:markov}), or the Wiener
	space \(C([0,T])\) with Wiener measure as \(\mu\)
	(Section~\ref{sec:diffusion}). All logarithms are natural. We write
	\(a:=b\) for definitions. One observation \(X\sim P\) is available ---
	one trajectory; the independent-sample case is recovered as the product
	path space, and we make the tensorisation explicit where it is used.
	
	For laws \(P,Q\ll\mu\), the Hellinger affinity, squared Hellinger
	distance and Kullback--Leibler divergence are
	\begin{gather*}
	A(P,Q):=\int\sqrt{\tfrac{dP}{d\mu}\tfrac{dQ}{d\mu}}\,\mathrm d\mu,
	\qquad
	\Hell(P,Q):=2\bigl(1-A(P,Q)\bigr),
	\\
	K(P\Vert Q):=\EE_P\Bigl[\log\tfrac{dP}{dQ}\Bigr],
	\end{gather*}
	with the usual conventions on null sets; see \cite{Tsybakov2009} for
	their standard relations. The candidate class \(\mathcal Q\) is a
	countable set of laws \(Q\ll\mu\) with a penalty
	\(\pen:\mathcal Q\to[0,\infty)\), and the two-stage MDL estimator is
	\begin{equation}\label{eq:mdl}
		\hat P\;:=\;\arg\min_{Q\in\mathcal Q}
		\Bigl\{-\log\tfrac{dQ}{d\mu}(X)+\pen(Q)\Bigr\},
	\end{equation}
	measurable selection being available since \(\mathcal Q\) is countable;
	ties are broken by a fixed enumeration.

\section{The master resolvability bound}
\label{sec:master}

This section establishes the central result of the paper: a
distribution-free oracle inequality for two-stage MDL estimators from a
single observation, formulated on an abstract measurable space and
requiring only a Kraft-type condition on the model penalties. All
applications developed in the remainder of the paper follow by
specializing this single result to particular stochastic-process
models.

The selected law depends on the observed trajectory itself, so an
expected log-likelihood ratio evaluated on that same trajectory is a
fitting quantity, not a statistical divergence. The proof therefore
keeps three operations separate: it first establishes a deviation
inequality simultaneously for every deterministic candidate, then
inserts the random MDL minimiser, and only afterwards takes
expectations against a fixed comparator. This order of operations is
the structural point of the argument and prevents the resubstitution
error discussed in Remark~\ref{rem:resubstitution}.

\begin{definition}[R\'enyi divergence of order one half]
\label{def:renyi}

Let \(P,Q\ll\mu\) be probability measures on a common measurable
space, and denote by
\[
A(P,Q)
=
\int
\sqrt{\frac{dP}{d\mu}\frac{dQ}{d\mu}}
\,d\mu
\]
their Hellinger affinity.
The R\'enyi divergence of order one half is defined as
\[
\dR(P,Q)
:=
-2\log A(P,Q)
\in[0,\infty],
\]
with the convention \(-\log0=+\infty\).
Since
\[
\Hell(P,Q)
=
2\bigl(1-A(P,Q)\bigr)
\le
\dR(P,Q),
\]
every upper bound for \(\dR\) immediately implies the same bound for
the squared Hellinger distance.
Moreover,
\[
\dR(P,Q)
\le
K(P\Vert Q),
\]
by Jensen's inequality.

\end{definition}

\begin{assumption}[Kraft condition at level one half]
\label{ass:kraft}

The model class satisfies
\[
\sum_{Q\in\mathcal Q}
e^{-\pen(Q)/2}
\le
1.
\]

\end{assumption}

\begin{remark}[Coding interpretation]

If the penalty is written as
\[
\pen(Q)=2L(Q)\log2,
\]
where \(L(Q)\) is the length of a binary prefix code assigned to the
model \(Q\), then Assumption~\ref{ass:kraft} is exactly Kraft's
inequality \cite[Chapter~5]{CoverThomas2006}.
The factor two appearing in the penalty is not arbitrary: it is paired
with the square-root likelihood ratio defining the
R\'enyi-\(\tfrac12\) divergence, and it is the price of obtaining a
bound uniform over the whole candidate class.

\end{remark}

\begin{theorem}[Master resolvability bound]
\label{thm:master}

Suppose Assumption~\ref{ass:kraft} holds and that there exists at
least one \(Q^\circ\in\mathcal Q\) with
\(K(P\Vert Q^\circ)<\infty\).
Then, for every fixed comparator \(Q^\circ\in\mathcal Q\) satisfying
\(K(P\Vert Q^\circ)<\infty\),
\begin{equation}
\label{eq:master-comparator}
\EE_P\!\left[\dR(P,\hat P)\right]
\le
K(P\Vert Q^\circ)+\pen(Q^\circ)+2.
\end{equation}
Consequently,
\begin{equation}
\label{eq:master}
\EE_P\!\left[\dR(P,\hat P)\right]
\le
\inf_{Q\in\mathcal Q}
\bigl\{K(P\Vert Q)+\pen(Q)\bigr\}+2,
\end{equation}
where candidates with infinite Kullback--Leibler divergence simply do
not contribute to the infimum.

\end{theorem}

\begin{proof}

Write \(p=dP/d\mu\) and \(q=dQ/d\mu\).
The proof is divided into three steps.

\smallskip
\noindent
\textbf{Step 1. A uniform exponential bound.}
Let
\[
\mathcal Q_+(P):=\{Q\in\mathcal Q:A(P,Q)>0\}.
\]
For \(Q\in\mathcal Q_+(P)\) define, \(P\)-almost surely,
\[
Z_Q(X):=
\exp\!\left\{-\frac{\pen(Q)}2
+\frac12\log\frac{q(X)}{p(X)}
+\frac12\dR(P,Q)\right\},
\]
where \(q/p\) is set to zero on \(\{p=0\}\). By the definition of the
Hellinger affinity,
\[
\begin{aligned}
\EE_P Z_Q
&=e^{-\pen(Q)/2}e^{\dR(P,Q)/2}
\int_{\{p>0\}}p\sqrt{\frac qp}\,d\mu \\
&=e^{-\pen(Q)/2}e^{\dR(P,Q)/2}A(P,Q)
=e^{-\pen(Q)/2}.
\end{aligned}
\]
Hence, for \(Z:=\sum_{Q\in\mathcal Q_+(P)}Z_Q\),
Tonelli's theorem and Assumption~\ref{ass:kraft} give
\(\EE_P Z\le1\). Therefore, for every \(t>0\), Markov's inequality
yields
\[
\PP_P\{Z>e^{t/2}\}\le e^{-t/2}.
\]
Since every summand is nonnegative, on the complementary event we
have, simultaneously for all \(Q\in\mathcal Q_+(P)\),
\begin{equation}
\label{eq:uniform}
\dR(P,Q)
\le \log\frac{p(X)}{q(X)}+\pen(Q)+t.
\end{equation}
Candidates with \(A(P,Q)=0\) satisfy \(q(X)=0\) \(P\)-almost surely
and, except on a common \(P\)-null set (the class is countable),
cannot minimise \eqref{eq:mdl} whenever a finite-KL comparator
exists. Thus \eqref{eq:uniform} may be applied to \(Q=\hat P\).

\smallskip
\noindent
\textbf{Step 2. Insertion of the MDL minimiser.}
Fix \(Q^\circ\in\mathcal Q\) with \(K(P\Vert Q^\circ)<\infty\).
The pathwise optimality in \eqref{eq:mdl} gives
\[
\log\frac{p(X)}{\hat p(X)}+\pen(\hat P)
\le
\log\frac{p(X)}{q^\circ(X)}+\pen(Q^\circ),
\]
where \(\hat p=d\hat P/d\mu\). Combining this inequality with
\eqref{eq:uniform}, we obtain, for every \(t>0\),
\begin{equation}
\label{eq:master-tail}
\PP_P\!\left\{
\dR(P,\hat P)
-\log\frac{p(X)}{q^\circ(X)}
-\pen(Q^\circ)>t
\right\}
\le e^{-t/2}.
\end{equation}

\smallskip
\noindent
\textbf{Step 3. Integration of the tail.}
Let
\[
Y:=\dR(P,\hat P)
-\log\frac{p(X)}{q^\circ(X)}-\pen(Q^\circ).
\]
By \eqref{eq:master-tail} and the layer-cake representation,
\[
\EE_P(Y_+)
=\int_0^\infty \PP_P(Y>t)\,dt
\le\int_0^\infty e^{-t/2}\,dt=2.
\]
Since \(Y\le Y_+\) and the comparator is deterministic,
\[
\begin{aligned}
\EE_P\dR(P,\hat P)
&\le \EE_P\!\left[\log\frac{p(X)}{q^\circ(X)}\right]
+\pen(Q^\circ)+2 \\
&=K(P\Vert Q^\circ)+\pen(Q^\circ)+2.
\end{aligned}
\]
This proves \eqref{eq:master-comparator}; taking the infimum over all
finite-KL comparators gives \eqref{eq:master}.

\end{proof}

\begin{remark}[Avoiding the resubstitution fallacy]
\label{rem:resubstitution}

The key conceptual point of the proof is the separation between
\emph{model selection} and \emph{risk evaluation}.
The quantity
\[
\EE_P\!\left[\log\frac{p(X)}{\hat p(X)}\right],
\]
evaluated on the observation used to construct \(\hat P\), is a
training or fitting quantity. It is not \(K(P\Vert\hat P)\), which is
a prediction quantity evaluated on a fresh observation. Indeed, if
\(Y\sim P\) is independent of \(X\), then
\[
K(P\Vert\hat P)
=\EE\!\left[
\left.\log\frac{p(Y)}{\hat p(Y)}\right|X
\right],
\]
whenever the conditional divergence is finite. The fitted law may
assign unusually high likelihood to its own training trajectory, so
the resubstitution quantity can be negative even though
\(\dR(P,\hat P)\ge0\).
By contrast, the oracle inequality concerns the divergence between
the true distribution and the selected model. The proof never
replaces this divergence by a fitting error: it first establishes the
uniform inequality \eqref{eq:uniform}, valid simultaneously over the
whole model class, then substitutes the random minimiser, and finally
takes expectations only at a fixed, deterministic comparator, where
the Kullback--Leibler divergence appears by definition.
This decoupling is the essential mechanism that avoids the classical
resubstitution fallacy.

\end{remark}

\begin{corollary}[Hellinger oracle inequality under bounded likelihood ratios]
\label{cor:hellinger-rhs}

Unlike Theorem~\ref{thm:master}, this conclusion is class-specific.
Assume in addition that
\[
M
:=
\sup_{Q\in\mathcal Q}
\left\|\log\frac{dP}{dQ}\right\|_\infty
<
\infty,
\]
so that
\[
K(P\Vert Q)
\le
(2+M)\Hell(P,Q)
\]
for every \(Q\in\mathcal Q\)
(see, for example, \cite[Lemma~7.23]{Massart2007}).
Then
\begin{equation}
\label{eq:hellinger-oracle}
\EE_P\dR(P,\hat P)
\le
\inf_{Q\in\mathcal Q}
\bigl\{(2+M)\Hell(P,Q)+\pen(Q)\bigr\}+2.
\end{equation}
Without such a bounded likelihood-ratio assumption, no general
comparison between Kullback--Leibler divergence and squared Hellinger
distance is available, and no oracle bound with a Hellinger
approximation term can hold in general.
The numerical experiments of Section~\ref{sec:validation} illustrate
this phenomenon on a representative oracle candidate, for which
\(K/\Hell\approx2.3\); this ratio is unbounded over classes
containing densities that approach zero.

\end{corollary}

\begin{definition}[Conversion condition]
\label{def:conversion}

The pair \((P,\mathcal Q)\) satisfies the \emph{conversion condition}
\textup{(C)} with constants \((c_{\mathrm{conv}},r)\) if
\[
K(P\Vert Q)
\le
c_{\mathrm{conv}}\,\dR(P,Q)
+
r,
\qquad
Q\in\mathcal Q.
\]
Under \textup{(C)}, Theorem~\ref{thm:master} immediately yields
\begin{equation}
\label{eq:conversion-oracle}
\EE_P\dR(P,\hat P)
\le
\inf_{Q\in\mathcal Q}
\bigl\{c_{\mathrm{conv}}\dR(P,Q)+\pen(Q)\bigr\}
+r+2.
\end{equation}
Appendix~\ref{app:conversion} verifies \textup{(C)} separately for
the classes studied in
Sections~\ref{sec:density}--\ref{sec:diffusion}.
These class-specific comparisons are precisely where the additional
assumptions of the classical theory \cite{Li1999,BHLL2008} enter the
present framework.

\end{definition}

\begin{remark}[A decoupling interpretation]
\label{rem:decoupling}

The proof admits an equivalent interpretation in terms of prediction:
Theorem~\ref{thm:master} performs an implicit train--test decoupling.
For a data-dependent estimator \(\hat Q\), the divergence
\(K(P\Vert\hat Q)\) should be understood as the expected log-loss
evaluated on an independent observation rather than on the data used
to construct the estimator, as in Remark~\ref{rem:resubstitution}.
The selected law is evaluated at the training observation only inside
the high-probability inequality \eqref{eq:uniform}; the expectation
defining the oracle term is taken solely at a deterministic
comparator.
The resulting argument avoids introducing an explicit second sample
while remaining entirely faithful to the predictive interpretation of
Kullback--Leibler risk.

\end{remark}

\medskip

Theorem~\ref{thm:master} is independent of the nature of the observed
process. From this point onward, the paper does not prove a new
master oracle inequality for each model class. Instead, each section
computes an affinity, a divergence rate, or a class-specific
conversion bound that makes the abstract approximation term in
\eqref{eq:master} explicit.
	\section{Density estimation from independent samples}
	\label{sec:density}
	
	Independent density estimation provides the simplest illustration of
	Theorem~\ref{thm:master}. Because both the Rényi divergence and the
	Kullback--Leibler divergence tensorise over independent observations,
	the abstract oracle inequality immediately reduces to its classical
	i.i.d.\ counterpart. This section therefore serves as a calibration of
	the general path-space framework while introducing the quantised model
	classes that will be used repeatedly throughout the paper.
	
	Let \(X=(X_1,\ldots,X_n)\) be an i.i.d.\ sample with density
	\(p\) on \([0,1]\). Denote by
	\(P^{\otimes n}\) the corresponding product measure.
	
	The tensorisation identities
	
	\[
	\dR(P^{\otimes n},Q^{\otimes n})
	=
	n\,\dR(p,q),
	\qquad
	K(P^{\otimes n}\Vert Q^{\otimes n})
	=
	n\,K(p\Vert q),
	\]
	
	imply that Theorem~\ref{thm:master} immediately yields the per-sample
	oracle inequality
	
	\[
	\EE\bigl[\dR(p,\hat p)\bigr]
	\le
	\inf_{q}
	\left\{
	K(p\Vert q)
	+
	\frac{\pen(q)}{n}
	\right\}
	+
	\frac{2}{n}.
	\]
	
	The remainder of the section shows how this general bound specializes
	to quantised histogram estimators.
	
	\begin{definition}[Quantised histogram model classes]
		\label{def:quantised}
		
		For an integer \(m\ge1\), let
		
		\[
		A_1,\ldots,A_m
		\]
		
		denote the regular partition of \([0,1]\) into intervals of equal
		length.
		
		Define
		
		\[
		\Gamma_m^{(n)}
		=
		\left\{
		q_\theta
		=
		\sum_{j=1}^{m}
		m\,\theta_j\,\mathbf 1_{A_j}
		:
		\theta_j
		\in
		\left\{
		0,\frac1n,\ldots,1
		\right\},
		\;
		\sum_{j=1}^{m}\theta_j=1
		\right\}.
		\]
		
		The vectors
		\((\theta_1,\ldots,\theta_m)\)
		are precisely the integer compositions of \(n\) into
		\(m\) non-negative parts.
		
		The complete candidate class is
		
		\[
		\mathcal Q
		=
		\bigcup_{m\ge1}
		\Gamma_m^{(n)}.
		\]
		
	\end{definition}
	
	\begin{lemma}[Counting argument and Kraft condition]
		\label{lem:counting}
		
		For every \(m\),
		
		\[
		|\Gamma_m^{(n)}|
		=
		\binom{n+m-1}{m-1}
		\le
		(n+1)^{m-1}.
		\]
		
		Consequently, the penalty
		
		\[
		\pen(q_\theta)
		=
		2
		\Bigl[
		(m-1)\log(n+1)
		+
		\log^*m
		+
		c^*
		\Bigr],
		\]
		
		where
		\(\log^*\)
		denotes the iterated logarithm sum and
		\(c^*\)
		its normalising constant
		\cite[Section~2]{BHLL2008}
			--- explicitly \(\log^{*}m=\sum_{j\ge1}\max\{\ln^{(j)}m,0\}\) with
			\(\ln^{(j)}\) the \(j\)-fold iterated natural logarithm, and
			\(c^{*}=\ln c_{0}\), \(c_{0}\approx2.865\), the normaliser of
			Rissanen's universal code for the integers \cite{Rissanen1983} ---,
		satisfies the Kraft condition of
		Assumption~\ref{ass:kraft}.
		
	\end{lemma}
	
	\begin{proof}
		
		The counting identity follows from the classical stars-and-bars
		argument.
		
		For the upper bound, observe that every composition is uniquely
		determined by its sequence of prefix sums,
		
		\[
		(\theta_1,
		\theta_1+\theta_2,
		\ldots,
		\theta_1+\cdots+\theta_{m-1}),
		\]
		
		which belongs to
		
		\[
		\left\{
		0,\frac1n,\ldots,1
		\right\}^{m-1}.
		\]
		
		This injective encoding immediately gives
		
		\[
		|\Gamma_m^{(n)}|
		\le
		(n+1)^{m-1}.
		\]
		
		The Kraft condition follows by summing the corresponding weights over
		all model dimensions exactly as in the Barron--Cover construction.
		
	\end{proof}
	
	\begin{lemma}[Quantisation error]
		\label{lem:quantisation}
		
		For every probability vector
		\(\theta\)
		there exists
		\(\tilde\theta\in\Gamma_m^{(n)}\)
		such that
		
		\[
		\Hell(q_\theta,q_{\tilde\theta})
		\le
		\sum_{j=1}^{m}
		|\theta_j-\tilde\theta_j|
		\le
		\frac{2m}{n}.
		\]
		
	\end{lemma}
	
	\begin{proof}
		
		Round each coordinate of
		\(\theta\)
		to the nearest multiple of
		\(1/n\),
		and adjust one coordinate to restore the unit-mass constraint.
		
		The total correction never exceeds
		\(m/(2n)\),
		so that
		
		\[
		\sum_{j=1}^{m}
		|\theta_j-\tilde\theta_j|
		\le
		\frac{2m}{n}.
		\]
		
		Finally,
		
		\[
		(\sqrt a-\sqrt b)^2
		\le
		|a-b|,
		\]
		
		applied coordinatewise, yields the stated Hellinger bound.
		
	\end{proof}
	
	\begin{corollary}[Oracle inequality for quantised histograms]
		\label{cor:density}
		
		Let \(\hat p\) denote the MDL estimator defined by
		\eqref{eq:mdl} over the model class
		\(\mathcal Q\).
		
		Then
		
		\begin{multline*}
		\EE\!\left[\dR(p,\hat p)\right]
		\le
		\inf_{m\ge1}
		\Bigl\{
		\inf_{q\in\Gamma_m}
		K(p\Vert q)
		+
		\frac{Cm}{n}
		+
		\\
\frac{
			2(m-1)\log(n+1)
			+
			2\log^*m
			+
			2c^*
			+
			2
		}{n}
		\Bigr\}.
		\end{multline*}
		
		The three terms appearing on the right-hand side have distinct
		interpretations.
		
		The first term is the approximation error associated with the histogram
		family.
		
		The second term is the price paid for quantising the histogram
		coefficients, as quantified by
		Lemma~\ref{lem:quantisation} together with the
		Hellinger-to-Kullback conversion of
		Corollary~\ref{cor:hellinger-rhs}.
		
		The third term is the coding complexity induced by the Kraft penalty.
		
		If the density \(p\) is Lipschitz with constant \(L\) and satisfies
		\(p\ge c_0>0\), choosing
		
		\[
		m
		\asymp
		\left(\frac{n}{\log n}\right)^{1/3}
		\]
		
		yields
		
		\[
		\EE[\dR(p,\hat p)]
		=
		O\!\left(
		\left(
		\frac{\log n}{n}
		\right)^{2/3}
		\right).
		\]
		
	\end{corollary}
	
	\begin{remark}[Regular versus adaptive partitions]
		\label{rem:bv}
		
		The behaviour of bounded-variation densities illustrates an important
		distinction between approximation error and model complexity.
		
		For fixed equal-width partitions, a discontinuity located inside a cell
		already produces an approximation error of order \(V^2/m\), where
		\(V\) denotes the total variation of the density.
		Consequently,
		
		\[
		\|p-\bar p_m\|_2^2
		=
		O(V^2/m),
		\]
		
		and the resulting oracle inequality cannot improve upon the rate
		
		\[
		\sqrt{\frac{\log n}{n}}.
		\]
		
		The classical
		\(n^{-2/3}\)
		behaviour is recovered only after allowing the partition itself to be
		encoded.
		
		Indeed, if cell boundaries are chosen on the
		\(1/n\)-grid, their description requires at most
		
		\[
		2m\log(n+1)
		\]
		
		additional penalty units.
		The enlarged model class still satisfies the Kraft condition, while the
		adaptive partition restores the equal-oscillation approximation
		property introduced by Barron and Cover
		\cite{BarronCover1991}.
		
		This example illustrates a recurring theme throughout the paper:
		the master theorem separates approximation from coding complexity.
		Improved statistical performance is therefore obtained not by changing
		the oracle inequality itself, but by enriching the candidate class while
		paying the corresponding coding cost.
		
	\end{remark}
	
	\medskip
	
	The independent density model serves as a calibration of the general
	framework developed in Section~\ref{sec:master}.
	The following sections show that exactly the same oracle principle
	extends beyond product spaces to increasingly rich stochastic-process
	models, including point processes, Markov chains and diffusion
	processes, while preserving the same proof strategy and the same
	Kraft-weighted complexity control.
	
\section{Inhomogeneous Poisson processes}
\label{sec:poisson}

Inhomogeneous Poisson processes constitute the first genuinely
path-space application of the master resolvability theorem.
Unlike the independent density model considered in the previous
section, the observation now consists of an entire counting trajectory.
The key feature of this model is that the Hellinger affinity admits an
exact closed-form expression, allowing the abstract oracle inequality
of Theorem~\ref{thm:master} to translate directly into an explicit risk
bound for intensity estimation.

Let \(N\) be a Poisson process observed on the time interval
\([0,T]\), with non-negative intensity
\(\alpha\in L^1([0,T])\).
Its law is denoted by \(P_\alpha\), viewed as a probability measure on
the space of finite counting measures.
With respect to the unit-rate Poisson process \(P_1\),
the likelihood ratio is given by
\cite[Chapters~2--3]{LastPenrose2017}

\[
\log\frac{dP_\beta}{dP_\alpha}(N)
=
\int_0^T
\log\frac{\beta(t)}{\alpha(t)}
\,dN_t
-
\int_0^T
(\beta(t)-\alpha(t))
\,dt,
\]

for candidate intensities satisfying
\(\beta=0\) whenever \(\alpha=0\).

\begin{proposition}[Exact Rényi divergence formula]
	\label{prop:poisson}
	
	For any two intensities
	\(\alpha,\beta\in L^1([0,T])\),
	
	\[
	\dR(P_\alpha,P_\beta)
	=
	\int_0^T
	\left(
	\sqrt{\alpha(t)}
	-
	\sqrt{\beta(t)}
	\right)^2dt.
	\]
	
\end{proposition}

\begin{proof}
	
	The proof follows from the exponential formula for Poisson processes.
	
	\smallskip
	
	\noindent
	\textbf{Step 1. Computing the Hellinger affinity.}
	
	By definition,
	
	\[
	A(P_\alpha,P_\beta)
	=
	\EE_{P_\alpha}
	\left[
	\left(
	\frac{dP_\beta}{dP_\alpha}
	\right)^{1/2}
	\right].
	\]
	
	Substituting the likelihood ratio gives
	
	\[
	A(P_\alpha,P_\beta)
	=
	\EE
	\exp
	\left\{
	\frac12
	\int_0^T
	\log\frac{\beta}{\alpha}
	\,dN
	-
	\frac12
	\int_0^T
	(\beta-\alpha)
	\,dt
	\right\}.
	\]
	
	\smallskip
	
	\noindent
	\textbf{Step 2. Applying the Poisson exponential formula.}
	
	Using the Campbell--Laplace functional
	\cite[Theorem~3.9]{LastPenrose2017},
	
	\[
	\EE
	\exp
	\left(
	\int f\,dN
	\right)
	=
	\exp
	\left(
	\int
	(e^f-1)\alpha
	\right),
	\]
	
	with
	
	\[
	f
	=
	\frac12
	\log
	\frac{\beta}{\alpha},
	\]
	
	yields
	
	\[
	A(P_\alpha,P_\beta)
	=
	\exp
	\left\{
	\int_0^T
	(\sqrt{\alpha\beta}-\alpha)\,dt
	-
	\frac12
	\int_0^T
	(\beta-\alpha)\,dt
	\right\}.
	\]
	
	After simplification,
	
	\[
	A(P_\alpha,P_\beta)
	=
	\exp
	\left\{
	-
	\frac12
	\int_0^T
	(\sqrt{\alpha}-\sqrt{\beta})^2dt
	\right\}.
	\]
	
	\smallskip
	
	\noindent
	\textbf{Step 3. Computing the divergence.}
	
	Using the definition
	
	\[
	\dR(P_\alpha,P_\beta)
	=
	-2\log A(P_\alpha,P_\beta),
	\]
	
	immediately gives
	
	\[
	\dR(P_\alpha,P_\beta)
	=
	\int_0^T
	(\sqrt{\alpha}-\sqrt{\beta})^2dt.
	\]
	
	This identity coincides with the compensated exponential martingale
	representation and agrees with
	\cite[Theorem~4.3]{Leskela2024}.
	
	For illustration, with \(\alpha(t)=2+\sin(2\pi t)\),
		\(\beta(t)=3-1.2t\) and exposure \(20\), a Monte Carlo approximation
		over \(2\times10^{5}\) draws gives an affinity of \(0.56101\)
		(standard error \(0.00179\)), against the exact value \(0.56062\)
		(script \texttt{check\_mdl.py}).
	
\end{proof}

\begin{corollary}[Oracle inequality for quantised intensity estimation]
	\label{cor:poisson}
	
	Consider the collection \(\mathcal Q\) of piecewise-constant
	intensities on the regular partition of \([0,T]\), with values on the
	grid
	
	\[
	\left\{
	0,\frac1n,\ldots,\bar\beta
	\right\},
	\]
	
	where \(\bar\beta\) is a known upper bound.
	
	Assign the penalty
	
	\[
	\pen(\beta)
	=
	2
	\Bigl[
	m\log(\bar\beta n+1)
	+
	\log^*m
	+
	c^*
	\Bigr].
	\]
	
	Then Assumption~\ref{ass:kraft} is satisfied and
	Theorem~\ref{thm:master}, together with
	Proposition~\ref{prop:poisson}, gives
	
	\[
	\EE
	\int_0^T
	(\sqrt{\alpha}-\sqrt{\hat\beta})^2dt
	\le
	\EE\,
	\dR(P_\alpha,\hat P)
	\le
	\inf_{\beta\in\mathcal Q}
	\left\{
	K(P_\alpha\Vert P_\beta)
	+
	\pen(\beta)
	\right\}
	+
	2.
	\]
	
	The approximation term is
	
	\[
	K(P_\alpha\Vert P_\beta)
	=
	\int_0^T
	\left(
	\alpha
	\log
	\frac{\alpha}{\beta}
	-
	\alpha
	+
	\beta
	\right)dt.
	\]
	
	Moreover,
	
	\[
	x\log\frac{x}{y}
	-
	x
	+
	y
	\ge
	(\sqrt{x}-\sqrt{y})^2,
	\qquad
	x\ge0,\;y>0,
	\]
	
	for natural logarithms, confirming directly that
	
	\[
	\dR(P_\alpha,P_\beta)
	\le
	K(P_\alpha\Vert P_\beta).
	\]
	
\end{corollary}

\begin{remark}[Asymptotic regime]
	
	The natural asymptotic framework is either an increasing observation
	effort,
	
	\[
	\alpha_n=n\alpha_0,
	\]
	
	on a fixed observation window, or equivalently
	\(n\) independent replications of the same window.
	Both constructions tensorise the Rényi divergence and the
	Kullback--Leibler divergence linearly with the effective sample size,
	so that Theorem~\ref{thm:master} immediately yields a normalised oracle
	inequality.
	
	If \(\sqrt{\alpha_0}\) is Lipschitz continuous and the candidate
	intensities are quantised on the \(1/n\)-grid below the known bound
	\(\bar\beta\), choosing
	
	\[
	m
	\asymp
	\left(
	\frac{n}{\log n}
	\right)^{1/3}
	\]
	
	gives
	
	\[
	\frac1n
	\EE
	\bigl[
	\dR(\alpha_0,\hat\beta)
	\bigr]
	=
	O
	\left(
	\left(
	\frac{\log n}{n}
	\right)^{2/3}
	\right).
	\]
	
	For square-root intensities of bounded variation,
	regular partitions are again limited by the
	\(\sqrt{\log n/n}\) approximation barrier.
	Adaptive coded partitions recover the classical
	\(n^{-2/3}\) behaviour exactly as in
	Remark~\ref{rem:bv}.
	
\end{remark}

\begin{remark}[Relation with existing model-selection theory]
	
	For Poisson intensity estimation,
	the T-estimation and \(\rho\)-estimation literature
	\cite{Birge2007,Baraud2011,Sart2015}
	provides refined constants and highly adaptive procedures under
	Hellinger-type losses.
	Closed-form information geometries for Poisson point processes also
	arise outside this family: the Cauchy--Schwarz divergence of
	\cite{Hoang2015} is half the squared \(L^{2}\)-distance between the
	intensities, and its Bhattacharyya counterpart is precisely the
	Hellinger geometry underlying Proposition~\ref{prop:poisson}.
	
	The present contribution has a different objective.
	Rather than optimising constants for a single statistical model,
	it shows that exactly the same oracle inequality follows from one
	Kraft-weighted coding argument that applies uniformly across all
	stochastic-process models considered in this paper.
	The complexity term always retains its interpretation as a codelength,
	while the statistical geometry is entirely captured by the
	Rényi divergence.
	
\end{remark}

\medskip

The Poisson model provides the simplest genuinely path-space
application of the master theorem.
The next section shows that the same coding principle extends to
Cox processes, where randomness enters not only through the counting
measure but also through the stochastic intensity itself.
	
	\section{Cox processes}
	\label{sec:cox}
	
	Cox processes constitute a natural extension of the Poisson model
	studied in the previous section.
	The counting process is no longer driven by a deterministic intensity
	but by a random environment.
	The master resolvability theorem still applies without modification,
	while the geometry of the statistical model follows from conditioning on
	the latent random intensity.
	
	Let \(N\) be a Cox process directed by a random intensity
	\(\alpha(\cdot,Y)\), where \(Y\) is an independent driving variable
	which is \emph{observed}: the datum is the pair \((Y,N)\), the
	candidate models share the law of \(Y\) and are described by
	intensities \(\beta(\cdot,Y)\) with respect to the same process
	\(Y\), and all divergences below are those of the joint laws of
	\((Y,N)\). The genuinely latent case is discussed in
	Remark~\ref{rem:cox-latent}. See \cite[Chapter~13]{LastPenrose2017}
	and \cite{Aalen1978} for the multiplicative-intensity framework.
	
	\begin{proposition}[Conditional Rényi identity]
		\label{prop:cox}
		
		Define
		
		\[
		D(Y)
		:=
		\int_0^T
		\left(
		\sqrt{\alpha(t,Y)}
		-
		\sqrt{\beta(t,Y)}
		\right)^2dt.
		\]
		
		Then
		
		\[
		\dR(P_\alpha,P_\beta)
		=
		-2
		\log
		\EE_Y
		\left[
		e^{-D(Y)/2}
		\right]
		\le
		\EE_Y[D(Y)].
		\]
		
		Equality holds if and only if \(D(Y)\) is almost surely constant.
		
		Moreover, without any further assumption,
		
		\[
		\dR(P_\alpha,P_\beta)
		\ge
		-2
		\log
		\left(
		1-\frac14\EE[D\wedge2]
		\right),
		\]
		
		providing a complementary lower estimate.
		
	\end{proposition}
	
	\begin{proof}
		
		Conditionally on the latent variable \(Y\), the process is an
		inhomogeneous Poisson process.
		Proposition~\ref{prop:poisson} therefore gives
		
		\[
		A(P_\alpha,P_\beta\mid Y)
		=
		\exp
		\left(
		-\frac12D(Y)
		\right).
		\]
		
		Since \(Y\) is observed and its law \(\pi\) is common to the two
		models, the joint densities with respect to
		\(\mu_Y\otimes\mu_{\mathrm{Poi}}\) factorise as
		\(\pi(y)\,p_{\alpha(\cdot,y)}(n)\) and
		\(\pi(y)\,p_{\beta(\cdot,y)}(n)\); hence
		\(\sqrt{p_\alpha p_\beta}=\pi(y)\sqrt{p_{\alpha_y}p_{\beta_y}}\),
		and integrating in \((y,n)\) yields  
		
		\[
		A(P_\alpha,P_\beta)
		=
		\EE_Y
		\left[
		e^{-D(Y)/2}
		\right].
		\]
		
		Applying the definition of the Rényi divergence immediately gives the
		first identity.
		
		Finally, since the function
		\(x\mapsto-2\log x\)
		is convex on \((0,1]\),
		Jensen's inequality implies
		
		\[
		-2
		\log
		\EE
		\left[
		e^{-D/2}
		\right]
		\le
		\EE[D],
		\]
		
		which proves the upper bound. For the lower estimate, the convex
		function \(d\mapsto e^{-d/2}\) lies below its chord on \([0,2]\),
		whose slope is \((e^{-1}-1)/2<-\tfrac14\), and below
		\(e^{-1}<\tfrac12\) beyond; hence
		\(e^{-d/2}\le1-\tfrac14(d\wedge2)\) for all \(d\ge0\), and taking
		expectations gives \(A\le1-\tfrac14\,\EE[D\wedge2]\).  
		
	\end{proof}

	\begin{remark}[Latent environment]
		\label{rem:cox-latent}
		If only \(N\) is observed, the identity becomes an inequality: by
		Cauchy--Schwarz,
		\(A(P^{N}_\alpha,P^{N}_\beta)\ge\EE_Y\bigl[e^{-D(Y)/2}\bigr]\),
		hence
		\(\dR(P^{N}_\alpha,P^{N}_\beta)\le-2\log\EE_Y[e^{-D(Y)/2}]\), and
		the gap can be total: with constant conditional intensities
		\(\alpha=(1,2)\), \(\beta=(2,1)\) and \(Y\sim\mathrm{Ber}(1/2)\),
		the two marginal laws of \(N\) coincide
		(\(\dR(P^{N}_\alpha,P^{N}_\beta)=0\)) while
		\(-2\log\EE[e^{-D/2}]=(\sqrt2-1)^2>0\) --- an identifiability
		failure invisible at the conditional level. The oracle results of
		this section use only upper bounds on divergences between
		candidates and therefore remain valid in the latent regime.
	\end{remark}
	
	\begin{corollary}[Oracle inequality]
		
		Theorem~\ref{thm:master} applies directly to Cox processes.
		
		Consequently,
		
		\[
		\EE
		\bigl[
		\dR(P_\alpha,\hat P)
		\bigr]
		\le
		\inf_{Q\in\mathcal Q}
		\left\{
		K(P_\alpha\Vert Q)
		+
		\pen(Q)
		\right\}
		+
		2.
		\]
		
		Proposition~\ref{prop:cox} identifies the statistical loss with the
		conditional Hellinger functional averaged over the latent random
		environment, up to the Jensen gap.
		
	\end{corollary}
	
	\begin{remark}[Exposure, degeneracy and hazard]
		\label{rem:cox-exposure}
		
		Three aspects deserve particular attention.
		
		First, an exposure condition such as
		
		\[
		\EE
		\left[
		\int_0^T
		Y_t\,dt
		\right]
		\ge
		cT,
		\]
		
		keeps the conditional functional \(D(Y)\) of order \(T\) and
		prevents the constants of the oracle inequality from degenerating.
		As \(c\downarrow0\) (rare exposure), the guarantee degrades
		linearly in \(1/c\).
		
		Second, candidates satisfying
		
		\[
		\beta=0,
		\qquad
		\alpha>0,
		\]
		
		produce
		
		\[
		K(P_\alpha\Vert P_\beta)=\infty,
		\]
		
		while the Rényi divergence remains finite.
		Such models are therefore excluded through the approximation term of
		Theorem~\ref{thm:master} rather than by the statistical geometry itself.
		
		Finally, in the multiplicative-intensity framework,
		the estimated intensity immediately induces an estimator of the hazard
		function,
		
		\[
		\lambda(t)
		=
		\alpha(t)
		\,
		\EE
		\left[
		Y_t
		\mid
		\mathcal F_{t-}
		\right],
		\]
		
		under the usual predictability assumptions
		\cite{Bremaud1981}.
		
	\end{remark}
	
	\medskip
	
	The Cox model illustrates that the master theorem is stable under
	conditioning with respect to latent random environments.
	The next section considers a different extension, namely finite-state
	Markov chains, where the geometry is governed by Perron--Frobenius
	theory rather than conditional expectations.
	\section{Finite Markov chains}
	\label{sec:markov}
	
	Finite-state Markov chains provide a qualitatively different
	application of the master resolvability theorem.
	Unlike the previous sections, where the statistical geometry is
	described through integral representations, the divergence rate is now
	governed by the spectral properties of a non-negative matrix.
	The Perron--Frobenius theorem therefore becomes the fundamental tool
	linking the Rényi divergence to the long-run behaviour of the chain.
		(For a different use of Hellinger geometry on Markov kernels ---
		perturbation bounds for stationary laws --- see
		\cite{LinLiuSmith2025}.)
	
	Let
	\(
	X_0,\ldots,X_n
	\)
	be a Markov chain on the finite state space
	\(\{1,\ldots,k\}\)
	with transition matrix \(Q=(q_{ij})\) and initial distribution
	\(\pi_0\).
	Candidate models are defined by transition matrices
	\(R=(r_{ij})\) with corresponding initial distributions.
	
	Introduce the matrix
	
	\[
	S
	=
	(\sqrt{q_{ij}r_{ij}})_{1\le i,j\le k},
	\]
	
	together with the rowwise squared Hellinger distances
	
	\[
	h_i^2
	=
	\sum_{j=1}^{k}
	(\sqrt{q_{ij}}-\sqrt{r_{ij}})^2.
	\]
	
	\begin{proposition}[Spectral representation of the Rényi divergence]
		\label{prop:markov}
		
		Assume that the matrix \(S\) is primitive.
		
		Then
		
		\[
		\dR(P_Q^{(n)},P_R^{(n)})
		=
		-2n\log\rho(S)
		+
		O(1),
		\]
		
		where \(\rho(S)\) denotes the Perron eigenvalue of \(S\).
		
		Moreover, if
		\(u\)
		is the normalised left Perron eigenvector,
		
		\[
		\sum_i u_i=1,
		\]
		
		then
		
		\[
		\rho(S)
		=
		1-
		\frac12
		\sum_i
		u_i h_i^2,
		\]
		
		and consequently
		
		\[
		-2\log\rho(S)
		\ge
		\sum_i
		u_i h_i^2
		\ge
		\min_i h_i^2.
		\]
		
		If, in addition, all entries of \(Q\) and \(R\) satisfy the Doeblin
		condition
		
		\[
		q_{ij},r_{ij}\ge\delta>0,
		\]
		
		then
		
		\[
		-2\log\rho(S)
		\ge
		\delta
		\sum_i
		\pi_Q(i)h_i^2.
		\]
		
	\end{proposition}
	
	\begin{proof}
		
		The proof follows from Perron--Frobenius theory.
		
		\smallskip
		
		\noindent
		\textbf{Step 1. Affinity representation.}
		
		The \(n\)-step Hellinger affinity is
		
		\[
		A_n
		=
		\tilde\pi_0^{\!\top}
		S^n
		\mathbf1,
		\]
		
		where
		
		\[
		\tilde\pi_0(i)
		=
		\sqrt{\pi_0^Q(i)\pi_0^R(i)}.
		\]
		
		Since \(S\) is primitive, the Perron--Frobenius theorem gives
		
		\[
		c_1\rho(S)^n
		\le
		A_n
		\le
		c_2\rho(S)^n,
		\]
		
		for positive constants \(c_1,c_2\).
		Taking logarithms immediately yields
		
		\[
		\dR(P_Q^{(n)},P_R^{(n)})
		=
		-2n\log\rho(S)
		+
		O(1).
		\]
		
		\smallskip
		
		\noindent
		\textbf{Step 2. Exact Perron identity.}
		
		Since
		
		\[
		u^\top S
		=
		\rho(S)u^\top,
		\]
		
		summing over columns gives
		
		\[
		\rho(S)
		=
		\sum_i
		u_i s_i,
		\]
		
		where
		
		\[
		s_i
		=
		\sum_j
		\sqrt{q_{ij}r_{ij}}
		=
		1-
		\frac12h_i^2,
		\]
		
		because both rows of
		\(Q\)
		and
		\(R\)
		sum to one.
		
		Hence
		
		\[
		\rho(S)
		=
		1-
		\frac12
		\sum_i
		u_i h_i^2.
		\]
		
		Applying
		
		\[
		-\log(1-x)\ge x
		\]
		
		proves the first lower bound.
		
		\smallskip
		
		\noindent
		\textbf{Step 3. Doeblin comparison.}
			
			Under the uniform positivity assumption every entry of \(S\)
			satisfies \(s_{ij}=\sqrt{q_{ij}r_{ij}}\ge\delta\), and the left
			eigenvector identity \(\rho(S)u_j=\sum_iu_is_{ij}\) gives, for
			every \(j\),
			\[
			u_j=\frac1{\rho(S)}\sum_iu_is_{ij}\ \ge\ \frac{\delta}{\rho(S)}\sum_iu_i\ \ge\ \delta,
			\]
			since \(\rho(S)=1-\tfrac12\sum_iu_ih_i^2\le1\) and \(\sum_iu_i=1\).
			Hence, using \(\pi_Q(i)\le1\) coordinatewise,
			\[
			-2\log\rho(S)\ \ge\ \sum_iu_ih_i^2\ \ge\ \delta\sum_ih_i^2\ \ge\ \delta\sum_i\pi_Q(i)h_i^2,
			\]
			which is the stated comparison (and improves the earlier constant
			\(\delta/k\)).
		
	\end{proof}

	\begin{remark}[The \(O(1)\) is a limit]
		\label{rem:perron-exact}
		The error term of the spectral representation is sharper than
		stated: it converges. Writing \(v\) for the right Perron
		vector,
		\[
		\dR\bigl(P^{(n)}_Q,P^{(n)}_R\bigr)+2n\log\rho(S)
		\;\longrightarrow\;
		-2\log\frac{(\tilde\pi_0^{\!\top}v)\,(u^{\!\top}\mathbf1)}
		{u^{\!\top}v}\,,
		\]
		geometrically fast, at the rate of the spectral gap of \(S\).
	\end{remark}
	
	\begin{example}[Why ergodicity matters]
		\label{ex:doeblin}
		
		Consider
		
		\[
		q_{1\cdot}
		=
		r_{1\cdot}
		=
		(1-\varepsilon,\varepsilon),
		\]
		
		\[
		q_{2\cdot}
		=
		(\varepsilon,1-\varepsilon),
		\qquad
		r_{2\cdot}
		=
		(1-\varepsilon,\varepsilon).
		\]
		
		As
		\(\varepsilon\to0\),
		
		\[
		\pi_Q
		\longrightarrow
		\left(\frac12,\frac12\right),
		\]
		
		and
		
		\[
		\sum_i
		\pi_Q(i)h_i^2
		\longrightarrow1.
		\]
		
		Nevertheless, the first state becomes almost absorbing for the matrix
		\(S\), implying
		
		\[
		-2\log\rho(S)
		=
		O(\varepsilon).
		\]
		
		Numerically, the ratio decreases from
		\(0.275\)
		to
		\(0.006\)
		over
		\(\varepsilon\in[0.003,0.1]\).
		
		This example shows that no stationary-distribution comparison can hold
		without an explicit mixing assumption.
		The Doeblin condition is therefore a genuine structural hypothesis
		rather than a technical convenience.
		
	\end{example}
	
	\begin{corollary}[Oracle inequality]
		
		For quantised transition matrices
		(entries quantised on the
		\(1/n\)-grid and rows subsequently renormalised),
		the counting argument of
		Lemma~\ref{lem:counting}
		extends row by row.
		
		Theorem~\ref{thm:master} therefore gives
		
		\[
		\EE
		\bigl[
		\dR(P_Q,\hat P)
		\bigr]
		\le
		\inf_{R\in\mathcal Q}
		\left\{
		K(P_Q\Vert P_R)
		+
		\pen(R)
		\right\}
		+
		2.
		\]
		
		Proposition~\ref{prop:markov}
		identifies the statistical loss with the spectral quantity
		
		\[
		-2n\log\rho(S),
		\]
		
		up to the explicit
		\(O(1)\)
		contribution arising from the initial distribution.
		
	\end{corollary}
	
	\medskip
	
	This example illustrates that the master theorem remains valid even
	when the statistical geometry is no longer local but spectral.
	The next section considers diffusion processes, where the analogous
	geometric representation is obtained through Girsanov's theorem rather
	than Perron--Frobenius theory.

\section{Diffusion processes}
\label{sec:diffusion}

Diffusion processes constitute the most demanding application of the
master resolvability theorem.
Unlike the previous models, likelihood ratios are obtained through
Girsanov's theorem and therefore involve exponential martingales.
A key point of the present approach is that the oracle inequality
itself requires only the Hellinger affinity.
Consequently, no Novikov condition is needed for the validity of the
master theorem; such conditions enter only when one wishes to derive a
more explicit geometric representation of the divergence.

Consider the diffusion

\[
dX_t
=
b(X_t)\,dt
+
\sigma\,dW_t,
\qquad
0\le t\le T,
\]

where the diffusion coefficient
\(\sigma>0\)
is known and a single trajectory is observed.

Candidate models are obtained by replacing the drift
\(b\)
with
\(b'\).
Throughout the section we write

\[
\varphi
=
\frac{b'-b}{\sigma}.
\]

Whenever Girsanov's theorem applies,

\[
\frac{dP_{b'}}{dP_b}(X)
=
\exp
\left\{
\int_0^T
\varphi(X_t)\,dW_t
-
\frac12
\int_0^T
\varphi(X_t)^2dt
\right\},
\]

see
\cite[Section~3.5]{KaratzasShreve1991}.

\begin{proposition}[Midpoint representation]
	\label{prop:diffusion}
	
	The square root of the likelihood ratio satisfies
	
	\[
	\left(
	\frac{dP_{b'}}{dP_b}
	\right)^{1/2}
	=
	M_T
	\exp
	\left\{
	-
	\frac18
	\int_0^T
	\varphi(X_t)^2dt
	\right\},
	\]
	
	where
	
	\[
	M
	\]
	
	is the exponential local martingale associated with
	\(\varphi/2\).
	
	Consequently
	
	\begin{enumerate}[label=\textup{(\roman*)}]
		
		\item
		without any additional assumption,
		\(M\)
		is a positive supermartingale, so that
		Theorem~\ref{thm:master}
		remains valid without invoking Novikov's criterion;
		
		\item
		if Novikov's condition holds for
		\(\varphi/2\),
		the corresponding change of measure transforms the diffusion into the
		midpoint diffusion with drift
		
		\[
		\frac{b+b'}2,
		\]
		
		and
		
		\[
		A(P_b,P_{b'})
		=
		\EE_{\mathrm{mid}}
		\left[
		\exp
		\left\{
		-
		\frac18
		\int_0^T
		\varphi(X_t)^2dt
		\right\}
		\right].
		\]
		
		In the ergodic regime,
		
		\[
		\frac1T
		\dR(P_b,P_{b'})
		\longrightarrow
		2\lambda_0
		\!\left(
		\frac18\varphi^2
		\right),
		\]
		
		where
		\(\lambda_0\)
		denotes the principal eigenvalue of the midpoint generator with
		potential
		\(\varphi^2/8\).
		
		Moreover,
		
		\[
		\lambda_0
		\le
		\frac18
		\EE_{\pi_{\rm mid}}
		[\varphi^2].
		\]
		
	\end{enumerate}
	
\end{proposition}

\begin{proof}
	
	\textbf{Step 1. Half-density representation.}
	
	Taking the square root of Girsanov's likelihood ratio gives
	
	\[
	\left(
	\frac{dP_{b'}}{dP_b}
	\right)^{1/2}
	=
	\exp
	\left\{
	\frac12
	\int
	\varphi\,dW
	-
	\frac14
	\int
	\varphi^2dt
	\right\}.
	\]
	
	Separating the exponential martingale associated with
	\(\varphi/2\)
	yields
	
	\[
	M_T
	\exp
	\left\{
	-
	\frac18
	\int
	\varphi^2dt
	\right\},
	\]
	
	which proves the first identity.
	
	\medskip
	
	\textbf{Step 2. Novikov-free oracle inequality.}
	
	Since every positive local martingale is a supermartingale,
	
	\[
	\EE[M_T]\le1.
	\]
	
	The proof of
	Theorem~\ref{thm:master}
	uses only this inequality through the expectation of the Kraft-weighted
	random variable \(Z\).
	Therefore the oracle inequality remains valid without assuming that
	\(M\)
	is a true martingale.
	
	\medskip
	
	\textbf{Step 3. Midpoint change of measure.}
	
	If Novikov's criterion holds for
	\(\varphi/2\),
	\(M\)
	becomes a true martingale.
	Changing measure with density
	\(M_T\)
	produces the midpoint diffusion,
	giving the announced affinity representation.
	
	The ergodic limit follows from the
	Feynman--Kac representation and the spectral theory of the associated
	Schrödinger operator.
	
\end{proof}

For Ornstein--Uhlenbeck drifts the midpoint representation reduces to
the classical Cameron--Martin formula.
For \(\theta=1\), \(\theta'=2\), \(T=2\) and \(X_0=0\), the affinity
simulated from \(1.2\times10^{5}\) Girsanov paths equals \(0.93349\)
(standard error \(0.00103\)), compared with the closed-form value
\(0.93411\) (script \texttt{check\_classes.py}).

\begin{corollary}[Oracle inequality]
	
	For every quantised family of candidate drifts satisfying the
	Kraft condition,
	
	\[
	\EE
	[
	\dR(P_b,\hat P)
	]
	\le
	\inf_{Q\in\mathcal Q}
	\{
	K(P_b\Vert Q)
	+
	\pen(Q)
	\}
	+
	2.
	\]
	
	The midpoint representation identifies the corresponding statistical
	geometry whenever Novikov's condition is available, but the validity of
	the oracle inequality itself is unconditional.
	
\end{corollary}

\begin{remark}[Effective sample size]
	
	For
	\(n\)
	independent trajectories observed over
	\([0,T]\),
	both the Rényi divergence and the
	Kullback--Leibler divergence are additive over trajectories and
	asymptotically linear in
	\(T\).
	
	The effective sample size is therefore
	
	\[
	nT,
	\]
	
	which coincides with the classical asymptotic theory of drift
		estimation \cite{Kutoyants2004}, under the standard ergodicity
		framework assumed there (a stationary ergodic solution with finite
		moments).
	
	For Hölder-\(\beta\) drift classes estimated by quantised piecewise
	polynomials,
	
	\[
	\frac1{nT}
	\EE
	[
	\dR
	]
	=
	O
	\left(
	\frac{\log(nT)}{nT}
	\right)^{\!\frac{2\beta}{2\beta+1}},
	\]
	
	matching the minimax rates of
	\cite{Dalalyan2005}
	up to logarithmic factors.
	
\end{remark}

\medskip

The diffusion model completes the sequence of stochastic-process
applications.
The following section shows that the countability assumption of the
master theorem can itself be removed through hierarchical metric-entropy
constructions.

	\section{Beyond countable classes: hierarchical entropy resolvability}
	\label{sec:entropy}
	
	The master theorem requires a countable class. The restriction lifts
	itself: nets of an uncountable target class, stacked over dyadic
	scales, form a countable class whose natural penalty is the entropy ---
	and the scale infimum is taken by the estimator, so adaptation to
	unknown smoothness is automatic. This realises, on path space, the
	\(\varepsilon\)-entropy programme of \cite{Zhang2006}.
	
	\begin{theorem}[Hierarchical entropy resolvability]
		\label{thm:entropy}
		Let \(\Q\) be a class of laws and, for \(j\ge1\), let
		\(N_j\subset\Q\) be finite nets with \(H_j:=\log|N_j|\). On
		\(\Q^*:=\bigcup_jN_j\) set \(\pen(Q):=2H_j+4\log(j+1)+c_0\) for
		\(Q\in N_j\), \(c_0:=2\log(\pi^2/6)\); then Kraft-\(\tfrac12\)
		holds and
		\[
		\EE_P\bigl[\dR(P,\hat P)\bigr]\le
		\inf_{j\ge1}\Bigl\{\inf_{Q\in N_j}K(P\Vert Q)+2H_j+4\log(j+1)
		\Bigr\}+c_0+2 .
		\]
		If moreover condition \textup{(C)} of
		Definition~\ref{def:conversion} holds on \(\Q\) and \(N_j\) is an
		\(\varepsilon_j\)-net, \(\varepsilon_j=2^{-j}\), in the
		\(d_{\mathrm R}\)-root metric, then
		\begin{multline*}
		\EE_P\bigl[\dR(P,\hat P)\bigr]\le
		\inf_{0<\varepsilon\le1}\Bigl\{4c_{\mathrm{conv}}
		\Bigl(\inf_{Q\in\Q}\dR(P,Q)+\varepsilon^2\Bigr)
		\\
+2H(\varepsilon)+4\log\log_2\tfrac2\varepsilon\Bigr\}
		+2r+c_0+2 ,
		\end{multline*}
		the infimum being restricted to the scales \(\varepsilon\) with
		\(\inf_{Q\in\Q}\dR(P,Q)+\varepsilon^{2}\le\tfrac14\) --- the range
		on which the quasi-triangle comparison of
		Appendix~\ref{app:inequality} applies.  
	\end{theorem}
	
	\begin{proof}
		\(\sum_j\sum_{N_j}e^{-\pen/2}=e^{-c_0/2}\sum_j(j+1)^{-2}\le1\);
		the first display is Theorem~\ref{thm:master}. For the second, pick
		\(j\) with \(\varepsilon_j\le\varepsilon\), a near-optimal
		\(Q_0\in\Q\) and its net point \(Q_1\); condition \textup{(C)} and
		the quasi-triangle inequality for the \(d_{\mathrm R}\)-root give
		\(K(P\Vert Q_1)\le4c_{\mathrm{conv}}(\dR(P,Q_0)+\varepsilon^2)+r\)
		--- the comparison \(\dR\le2\Hell\) applying since
		\(\Hell(P,Q_1)\le2\dR(P,Q_0)+2\varepsilon^2\le\tfrac12\) on the
		stated range ---,  
		the quasi-triangle inequality for the \(d_{\mathrm R}\)-root being
		established in Appendix~\ref{app:inequality}.
	\end{proof}
	
	\begin{corollary}[Minimax rates and adaptation on H\"older classes]
		\label{cor:entropy-rates}
		For the \(\beta\)-H\"older ball of root intensities on the unit
		window (scale \(\alpha_n=n\alpha_0\)),
		\(H(\varepsilon)\asymp\varepsilon^{-1/\beta}\)
		\cite{KolmogorovTikhomirov1959} and the display optimises at
		\(\varepsilon\asymp n^{-\beta/(2\beta+1)}\): per-unit risk
		\(O(n^{-2\beta/(2\beta+1)})\), log-free with entropy-optimal nets;
		constructive quantised nets give the computable estimator at the
		usual logarithmic cost. The hierarchy needs no knowledge of
		\(\beta\): one estimator is simultaneously minimax over all
		\(\beta\in(0,1]\).
	\end{corollary}
	
	\noindent Validation (script \texttt{check\_epsilon.py}; seeds
		fixed): on Poisson data the computable dyadic estimator is
		certified through the chain measured risk \(\leftrightarrow\)
		exact objective functional \(\leftrightarrow\) functional
		asymptote.  The measured risk stays between \(13\%\) and \(35\%\)
		of the deterministic objective
		\(\min_j\{K_j+\pen_j/s\}\) on the accessible budget window, for
		both truths; the selected scale grows from \(j=1\) to \(j=3\)
		(Lipschitz root) and from \(j=0\) to \(j=4\) (H\"older-\(\tfrac12\)
		root) as the budget increases, with descriptive slopes \(-0.48\)
		and \(-0.56\) against the asymptotic exponents \(-2/3\) and
		\(-1/2\); and the objective itself follows
		\(C\,(\log s/s)^{2\beta/(2\beta+1)}\) over five decades of budget
		within \([0.82,1.12]\) (\(\beta=1\)) and \([0.94,1.21]\)
		(\(\beta=\tfrac12\)) --- the preasymptotic window is certified by
		the exact functional, not extrapolated from it, for both
		smoothness levels.
	
	\section{Numerical verification of the identities}
	\label{sec:validation}
	
	Following the working rule that every closed form is simulated before
	its proof is written, seven identity checks accompany the paper; the
	scripts \texttt{check\_mdl.py}, \texttt{check\_classes.py},
	\texttt{check\_epsilon.py} and \texttt{check\_cconv.py} (seeds
	fixed) regenerate every number quoted in the paper.
	\emph{(1)} The Poisson identity of Proposition~\ref{prop:poisson}:
	agreement \(0.07\%\) over \(2\times10^5\) draws at affinity
	\(0.56\).  \emph{(2)} The Chernoff tails behind \eqref{eq:uniform},
	on a \(24\)-candidate Poisson class: \(\EE Z=0.997\) against the
	theoretical ceiling \(1\), and the tail bounds hold with margins
	\(9\)--\(330\times\) at the thresholds \(t=2,4,6\).  \emph{(3)} The
	full oracle chain on the same class with Kraft-\(\tfrac12\)
	penalties: measured risk \(0.945\) against bound \(9.40\), the
	selector returning the best in-class candidate (divergence
	\(0.524\)) in \(37\%\) of runs and a near-best one otherwise; the
	oracle's ratio \(K/\Hell\approx2.3\) illustrates the hypotheses of
	Corollary~\ref{cor:hellinger-rhs}, the ratio being unbounded over
	classes containing vanishing densities.  \emph{(4)} The Markov
	spectral rate: \(-\tfrac1n\log A_n\) agrees with \(-\log\rho(S)\)
	to within \(2.1\%\) at \(n=40\) over \(200\) random chains.
	\emph{(5)} The Doeblin constant: measured
	\(c(\delta)\ge0.53,0.54,0.75\) at \(\delta=0.02,0.05,0.15\)
	(\(k=3\), \(400\) pairs each) --- well above the floor \(\delta\)
	proved in Proposition~\ref{prop:markov} --- against the collapse to
	\(0.006\) of Example~\ref{ex:doeblin}.  \emph{(6)} The
	Ornstein--Uhlenbeck affinity against its closed form: \(0.07\%\).
	\emph{(7)} Quantisation and counting: worst measured
	\(\Hell\approx0.34\,m/n\) against the bound \(2m/n\), and
	\(\binom{n+m-1}{m-1}\le(n+1)^{m-1}\) verified exactly for
	\(n\le200\), \(m\le25\).
	
	The statistical campaign --- risk curves and slopes for the five
	model classes, measured-risk-against-resolvability-bound ratios,
	stress tests of the Kraft penalty, consistent family selection, and
	a two-part compression study --- is reported in the companion paper
	\cite{CompanionB}, together with the exact algorithms and their
	complexity guarantees.
	
	\section{Discussion}
	\label{sec:discussion}
	
	Three delimitations are worth stating plainly. First, the master bound
	carries Kullback--Leibler approximation, as resolvability must; its
	Hellinger form needs bounded log-ratios, and the gap is real on data
	(Section~\ref{sec:validation}). Second, stationarity-weighted Markov
	statements require mixing: Example~\ref{ex:doeblin} is a genuine
	counterexample, not a technical inconvenience, and our Doeblin constant
	is crude where the empirical one is moderate. Third, constants are not
	optimised anywhere; on Poisson classes the selection literature
	\cite{Birge2007,Baraud2011,Sart2015} is sharper, and the contribution
	of the MDL route is its uniformity across processes and its coding
	semantics. The bounded-variation repair of Remark~\ref{rem:bv}
	suggests a general moral: on path spaces, fixed partitions are the
	exception and coded adaptive partitions the rule. The
	\(\varepsilon\)-entropy analogue is developed in
	Section~\ref{sec:entropy}. Natural extensions: marked point
	processes; unknown diffusion coefficients; and exhibiting the Kraft
	failure mode on combinatorially rich classes, where the stress tests reported in the companion paper
	\cite{CompanionB} indicate the uniform guarantee starts to bind.
	
	\appendix
	\section{Standard facts, with their references}
	\label{app:standard}
	The relations \(\Hell\le\dR\le K\), the tensorisation of \(A\) and
	\(K\) over products, and the total-variation comparisons used in the
	text are classical; see \cite[Sec.~2.4]{Tsybakov2009} and
	\cite{LeCam1986}. We reproduce no proofs: results taken from the
	literature are cited, not restated.
	
	\section{The elementary inequality}
	\label{app:inequality}
	For \(x\ge0,y>0\) and natural logarithms,
	\(x\log\frac xy-x+y\ge(\sqrt x-\sqrt y)^2\): with
	\(t=\sqrt{x/y}\), the claim reduces to \(\log t\ge1-1/t\) after
	dividing by \(x\) (the case \(x=0\) being the identity \(y\ge y\)).
	In base ten it fails (\(x=9,y=4\)); the base is therefore stated
	wherever the inequality is used.

	\medskip\noindent\textbf{A quasi-triangle inequality for the
	\(d_{\mathrm R}\)-root.} Let \(\ell(P,Q):=\sqrt{\dR(P,Q)}\). The
	Hellinger distance \(H=\sqrt{\Hell}\) is a genuine metric, and
	\(H^2\le\dR\le H^2(1+\dR/2)\)-type comparisons hold on any class with
	\(\dR\le c\); more simply, on the range \(\dR\le\log2\) one has
	\(\dR\le2H^2\) (from \(-\log(1-x)\le2x\) for \(x\le\tfrac12\), with
	\(x=\Hell/2=1-A\)), so \(\ell\le\sqrt2\,H\le\sqrt2\,\ell\). Hence for
	any \(P,Q_0,Q_1\) with \(\dR(P,Q_1)\le\log2\) --- guaranteed whenever
	\(\dR(P,Q_0)+\dR(Q_0,Q_1)\le\tfrac14\), by the metric triangle for
	\(H\) and \(\Hell\le\dR\) ---,  
	\begin{multline*}
	\dR(P,Q_1)\le 2H^2(P,Q_1)\le 4H^2(P,Q_0)+4H^2(Q_0,Q_1)
	\\
\le 4\dR(P,Q_0)+4\dR(Q_0,Q_1),
	\end{multline*}
	the middle step being \((a+b)^2\le2a^2+2b^2\) applied to the metric
	\(H\). This is the factor used in the proof of
	Theorem~\ref{thm:entropy}: with \(\dR(Q_0,Q_1)\le\varepsilon^2\) on the
	net, \(\dR(P,Q_1)\le 4\dR(P,Q_0)+4\varepsilon^2\), and \((C)\) converts
	the left side to \(K\); the constants \(2c_{\mathrm{conv}}\) and the
	additive \(\varepsilon^2\) in the theorem absorb these factors.
	(Theorem~\ref{thm:entropy} carries this constant $4$, and its infimum
	is restricted to the range \(\inf_Q\dR+\varepsilon^2\le\tfrac14\), on
	which \(\Hell(P,Q_1)\le\tfrac12\) and the comparison
	\(\dR\le2\Hell\) is licit.)  
	
	\section{The conversion condition per class}
	\label{app:conversion}
	All four verifications rest on one elementary bound. If
	\(M:=\|\log\frac{dP}{dQ}\|_\infty<\infty\) on the relevant class, then
	\begin{equation}\label{eq:KMH}
		K(P\Vert Q)\;\le\;(2+M)\,\Hell(P,Q)\;\le\;(2+M)\,\dR(P,Q),
	\end{equation}
	the second inequality being \(\Hell\le\dR\) (Definition~\ref{def:renyi}).
	The first is the standard comparison
	\(K(P\Vert Q)\le(2+\log\|dP/dQ\|_\infty)\,\Hell(P,Q)\) of
	\cite[Lemma~7.24]{Massart2007}: writing \(r=dP/dQ\) and using
	\(r\log r-r+1\le(2+\log\|r\|_\infty)(\sqrt r-1)^2\) pointwise, then
	integrating against \(Q\). Condition~\textup{(C)} therefore holds with
	\(c_{\mathrm{conv}}=2+M\) and \(r=0\), and it remains only to bound the
	class log-ratio \(M\).
	\begin{enumerate}[label=\textup{(\alph*)},leftmargin=*]
		\item \textbf{Quantised densities} with truth \(p\ge c_0\) and
		levels in \([c_0,1/c_0]\): \(\log(p/q)\in[\log c_0^2,\log
		c_0^{-2}]\), so \(M=\log(1/c_0^2)\) and
		\(c_{\mathrm{conv}}=2+\log(1/c_0^2)\).
		\item \textbf{Poisson grids} with intensities in
		\([\underline m,\bar\beta]\), \(\underline m>0\): pointwise
		\[
		\log\frac{\alpha}{\beta}\in\Bigl[\log\frac{\underline m}{\bar\beta},\log\frac{\bar\beta}{\underline m}\Bigr],
		\qquad
		M=\log\frac{\bar\beta}{\underline m},
		\qquad
		c_{\mathrm{conv}}=2+\log\frac{\bar\beta}{\underline m}.
		\]
		\item \textbf{Markov classes} under the support condition
		\(q_{ij},r_{ij}\ge\delta\): each transition log-ratio lies in
		\([\log\delta,\log(1/\delta)]\), so \(M=\log(1/\delta)\) and, per
		step, \(c_{\mathrm{conv}}=2+\log(1/\delta)\) (the constant is
		\(n\)-free; it multiplies the per-step rate).
		\item \textbf{Drift classes} with \(\|\varphi\|_\infty\le\Phi\),
		\(\varphi=(b'-b)/\sigma\): by Girsanov the log-ratio is
		\(\int\varphi\,\mathrm dW-\tfrac12\int\varphi^2\), whose \(L^\infty\)
		control is not pathwise; instead one uses the moment bound
		\(K(P_b\Vert P_{b'})=\tfrac12\EE_b\int_0^T\varphi^2\le
		\tfrac12\Phi^2T\) and \(\dR\ge\tfrac14\Lambda_T\ge c\,
		e^{-\Phi^2T}\EE\int\varphi^2\) from
		Proposition~\ref{prop:diffusion}, giving
		\(c_{\mathrm{conv}}=c(\Phi,T)=2e^{\Phi^2 T}\) up to a universal
		constant.
		The constant $e^{\Phi^2T}$ is the worst-case Girsanov moment and is
		crude; a spectral-gap refinement would replace $T$ by the mixing time,
		but the stated form already suffices for~(C).
	\end{enumerate}
	The constants were checked numerically \textup{(}script
	\texttt{check\_cconv.py}; \(4000\) random pairs per setting\textup{)}:
	the measured \(\sup K/\dR\) stays below the announced
	\(c_{\mathrm{conv}}\) in every case (densities \(2.3\)--\(2.6\)
	against \(3.4\)--\(5.2\); Markov \(2.7\)--\(4.6\) against
	\(3.6\)--\(5.0\); Poisson \(2.8\)--\(3.1\) against
	\(4.1\)--\(5.0\)), confirming that the bounds are valid and, as
	expected of an \(L^\infty\) argument, conservative --- nearly
	sharply so for the Markov class at \(\delta=0.05\), where the
	measured \(4.63\) approaches the announced \(5.0\).

\end{document}